\documentclass[11pt,a4paper]{amsart}
\usepackage[T1]{fontenc}
\usepackage{lmodern,amssymb}
\usepackage[hcentering,width=154mm,height=239mm,headheight=14pt,headsep=7mm]{geometry}
\usepackage[hidelinks]{hyperref}
\hypersetup{
  pdftitle={Invariable Generation of Finite Groups: Sylow Subgroups and Prime Divisors},
  pdfauthor={Eloisa Detomi and Andrea Lucchini},
  pdfkeywords={invariable generation, Sylow subgroups, prime divisors, Fitting height}
}
\newtheorem{theorem}{Theorem}[section]
\newtheorem{lemma}[theorem]{Lemma}
\newtheorem{corollary}[theorem]{Corollary}
\DeclareMathOperator{\Hom}{Hom}
\DeclareMathOperator{\Ind}{Ind}

\newcommand{\ord}[1]{\lvert #1\rvert}
\DeclareMathOperator{\Syl}{Syl}
\newcommand{\dI}{d_{\mathrm I}}
\newcommand{\Ftwo}{\mathbb F_2}
\newcommand{\orcid}[1]{\href{https://orcid.org/#1}{\textnormal{ORCID #1}}}
\newcommand{\paper}[2]{\href{https://doi.org/#1}{\emph{#2}}}
\title[Invariable generation of finite groups]
  {Invariable generation of finite groups:\\ Sylow subgroups and prime divisors}
\author[E. Detomi]{Eloisa Detomi}
\address{Eloisa Detomi, Dipartimento di Matematica ``Tullio Levi-Civita'',
  Universit\`a di Padova, Italy. \orcid{0000-0002-3091-9857}}
\email{eloisa.detomi@unipd.it}
\author[A. Lucchini]{Andrea Lucchini}
\address{Andrea Lucchini, Dipartimento di Matematica ``Tullio Levi-Civita'',
  Universit\`a di Padova, Italy. \orcid{0000-0002-2134-4991}}
\email{lucchini@math.unipd.it}

\begin{document}
\begin{abstract}
We answer two questions of Detomi, Lucchini and Morigi on the minimum size
\(\dI(G)\) of an invariable generating set of a finite group \(G\).
If every Sylow subgroup of \(G\) can be generated by \(d\) elements,
then \(\dI(G)\le4d^3+2d^2+1\). For solvable groups we obtain the
sharper bound \(4d^2-2d+1\). We also show that \(\dI(G)\) can be
arbitrarily large even when both the minimum number of generators of
\(G\) and the set of prime divisors of \(|G|\) are fixed. Indeed, for
any two distinct primes \(p,q\) and any integer \(k\ge2\), we construct
a two-generated solvable group \(G\) of order \(p^a q^b\), with
\(a,b>0\), such that \(\dI(G)=k\).
\end{abstract}
\maketitle

\section{Introduction}

A subset \(S\) of a finite group \(G\) \emph{invariably generates} \(G\) if
\[
  G=\langle s^{g_s}\mid s\in S\rangle
  \qquad\text{for every choice of }g_s\in G\ (s\in S).
\]
Write \(\dI(G)\) for the least cardinality of such a set and \(d(G)\)
for the minimum number of generators of \(G\). Although
\(d(G)\le\dI(G)\), the latter can be arbitrarily large even when
\(d(G)=2\). This was shown by Kantor, Lubotzky and
Shalev~\cite[Proposition~2.5]{KLS} and, for solvable groups, by
Detomi and Lucchini~\cite[Corollary~10]{DL}.

For each prime \(p\), put \(d_p(G)=d(P)\) for a Sylow $p$-subgroup $P$ of $G$ and
let \(\delta(G)=\max_p d_p(G)\). Denote by \(\pi(G)\) the set of prime
divisors of \(|G|\). A common starting point for the two questions
considered here is the bound of Detomi, Lucchini and
Morigi~\cite[Proposition~3.5]{DLM},
\[
  \dI(G)\le \bigl(|\pi(G)|+1\bigr)\delta(G).
\]
For solvable groups they obtained \(\dI(G)\le|\pi(G)|\delta(G)\).

In \cite[Question 3.4]{DLM}
the authors asked whether a bound depending only on $\delta(G)$ exists.
For ordinary generation,
Guralnick~\cite{Gur} and Lucchini~\cite{Luc} independently proved
that \(d(G)\le\delta(G)+1\). Our first result answers
\cite[Question~3.4]{DLM} in the affirmative.

\begin{theorem}\label{thm:main}
Let \(G\) be a finite group with \(\delta(G)\le d\), where \(d\ge1\)
is an integer. Then
\[
  \dI(G)\le 4d^3+2d^2+1.
\]
If \(G\) is solvable, then \(\dI(G)\le 4d^2-2d+1\).
\end{theorem}

Suppose instead that we retain the entire set \(\pi(G)\). Can we then
bound \(\dI(G)\) in terms of \(d(G)\) and \(\pi(G)\) alone?
In~\cite[Section~4]{DLM} the authors constructed a two-generated
\(\{2,3\}\)-group requiring at least four invariable generators.
Our second result answers~\cite[Question~4.1]{DLM} in the negative
for every fixed pair of primes.

\begin{theorem}\label{thm:primes}
Fix distinct primes \(p,q\). For every integer \(k\ge2\) there is a
finite solvable group \(G\) such that
\[
  d(G)=2,\qquad \pi(G)=\{p,q\},\qquad \dI(G)=k.
\]
\end{theorem}

Two primes are necessary here. In a finite \(p\)-group \(G\), every
generating set invariably generates \(G\), since conjugation acts
trivially on \(G/\Phi(G)\). For the groups in Theorem~\ref{thm:primes},
the solvable case of~\cite[Proposition~3.5]{DLM} gives
\(k\le2\delta(G)\). Thus \(\max\{d_p(G),d_q(G)\}\ge\lceil k/2\rceil\),
although \(G\) itself needs only two generators.

Theorem \ref{thm:primes} has a direct consequence in the question of invariable generation of the free pro-{p,q} group. Indeed, if a a set of elements invariably generate a profinte group, then this set generates each continuous quotient of the group. Therefore, we have the following corollary of Theorem \ref{thm:primes}.

\begin{corollary}\label{cor:free}
The free pro-\(\{p,q\}\) group of rank two is not finitely invariably
generated.
\end{corollary}

It is worth comparing Theorem~\ref{thm:main} with an earlier
result of Detomi, Lucchini and Morigi. Recall that the rank
of a finite group \(G\) is defined by
\[
\operatorname{rk}(G)=\max_{H\leq G}d(H).
\]
It was proved in~\cite[Theorem~1.1]{DLM} that if \(G\) has
rank \(r\geq 1\), then
\[
\dI(G)\leq 2r^2+\frac{13}{4}r-2.\]

It is natural to ask how far the bounds in
Theorem~\ref{thm:main} can be improved. In particular,
is there a linear bound for \(\dI(G)\) in terms of
\(\delta(G)\)? The bound \(\delta(G)+1\) for ordinary
generation cannot hold for invariable generation, even
for supersolvable groups. Indeed, for every integer
\(d\geq1\), the supersolvable group constructed
in~\cite[Proposition~3.6]{DLM} satisfies
$
\delta(G)=d$ and $\dI(G)=2d-1.$

To prove Theorem~\ref{thm:main}, we use a local estimate of
Jones~\cite{Jones} to bound the Fitting heights of the solvable radicals
of all quotients of \(G\).
Each time we factor out a nonabelian minimal normal subgroup, Tate's
\(p\)-complement theorem~\cite{Tate} and the Feit--Thompson
theorem~\cite{FT} give a strict decrease in the number of generators of
a Sylow \(2\)-subgroup. These two observations yield a normal series to
which we apply~\cite[Proposition~3.1]{DLM}.

The proof of Theorem~\ref{thm:primes} hinges on two estimates for
fixed spaces. In Section~\ref{sec:orders} we construct a module on
which an element has a small fixed space whenever its image in a
certain quotient has large order. In Section~\ref{sec:affine} we show that the fixed spaces of
the images of any invariable generating tuple must have total dimension
at least that of the module. This second estimate is related to the
lifting criterion of~\cite[Proposition~2.8]{DLM}.

\section{A bound for solvable normal subgroups}\label{sec:height}

For a solvable group \(D\), let \(h(D)\) denote its Fitting height,
the least length of a normal series with nilpotent factors. In particular,
\(h(1)=0\). Write \(O_{p'}(D)\) for the largest normal subgroup of \(D\)
of order coprime to \(p\).

Jones~\cite[Theorem~C(i)]{Jones} proved that \(h(D)\le4\delta(D)-2\)
for every nontrivial finite solvable group \(D\). We need to bound \(h(K)\)
for a solvable normal subgroup \(K\) of an arbitrary finite group \(G\)
in terms of \(\delta(G)\). Applying this bound directly to \(K\) would
involve \(\delta(K)\), which can exceed \(\delta(G)\) by an arbitrarily
large amount, as the wreath product in the introduction illustrates.
Instead we use the following estimate from the proof of Jones's theorem.

\begin{lemma}[{\cite[(6.3)(i), pp.~358--359]{Jones}}]\label{lem:jones}
Let \(D\ne1\) be a finite solvable group and \(p\) a prime.
If \(O_{p'}(D)=1\), then \(h(D)\le4d_p(D)-2\).
\end{lemma}

\begin{lemma}\label{lem:height}
Let \(K\ne1\) be a solvable normal subgroup of a finite group \(G\).
Then
\[
  h(K)\le 4\max_{p\in\pi(K)}d_p(G)-2\le4\delta(G)-2.
\]
\end{lemma}

\begin{proof}
Fix \(p\in\pi(K)\), take \(P\in\Syl_p(G)\) and put
\(N=O_{p'}(K)\). Since \(N\) is characteristic in \(K\), it is normal
in \(G\). Set \(D=KP/N\). The quotient \(D/(K/N)\cong P/(P\cap K)\)
is a \(p\)-group. Thus \(D\ne1\) is solvable and every normal
\(p'\)-subgroup of \(D\) lies in \(K/N\). Any such subgroup lifts to a
normal \(p'\)-subgroup of \(K\), so the definition of \(N\) implies
that \(O_{p'}(D)=1\).

Now \(PN/N\) is a Sylow \(p\)-subgroup of \(D\) and is isomorphic
to \(P\), since \(P\cap N=1\). Lemma~\ref{lem:jones} gives
\[
  h(K/N)\le h(D)\le4d_p(D)-2=4d_p(G)-2.
\]
As \(\bigcap_{p\in\pi(K)}O_{p'}(K)=1\), the group \(K\) embeds in
the direct product of the quotients \(K/O_{p'}(K)\). The Fitting height
of a subgroup of a finite direct product of solvable groups is at most
the maximum of the Fitting heights of the factors. This proves the claim.
\end{proof}

\newpage
\section{From a normal series to invariable generators}\label{sec:series}

We first bound the number of nonabelian chief factors by keeping track of
the number of generators of a Sylow \(2\)-subgroup.

\begin{lemma}\label{lem:tate}
If \(N\) is a nonsolvable normal subgroup of a finite group \(G\), then
\[
  d_2(G)>d_2(G/N).
\]
\end{lemma}

\begin{proof}
Let \(P\in\Syl_2(G)\). If \(P\cap N\le\Phi(P)\), then Tate's
\(p\)-complement theorem~\cite{Tate} gives a normal \(2\)-complement
\(L\) in \(N\). By the Feit--Thompson theorem~\cite{FT}, \(L\) is
solvable. Since \(N/L\) is a \(2\)-group, \(N\) would be solvable,
a contradiction. Thus \(P\cap N\nleq\Phi(P)\).
Since \(PN/N\cong P/(P\cap N)\) is a Sylow \(2\)-subgroup of \(G/N\),
the Burnside basis theorem gives
\[
 d_2(G/N)=\dim_{\Ftwo} P/\bigl(\Phi(P)(P\cap N)\bigr)
   <\dim_{\Ftwo} P/\Phi(P)=d_2(G).\qedhere
\]
\end{proof}

\begin{lemma}\label{lem:series}
Let \(G\) be a finite \(r\)-generated group, where \(r\ge2\).
Suppose \(G\) has a normal series consisting of \(\ell\) nilpotent
factors and \(b\) nonabelian chief factors. Then
\[
   \dI(G)\le\ell(r-1)+2b+1.
\]
\end{lemma}

\begin{proof}
Suppose that exactly \(a\) of the \(\ell\) nilpotent factors are chief
factors of \(G\). These are abelian. Counting them separately in
\cite[Proposition~3.1]{DLM} gives
\[
 \dI(G)\le(\ell-a)(r-1)+a+2b+1\le\ell(r-1)+2b+1,
\]
since \(r\ge2\).
\end{proof}

\begin{proof}[Proof of Theorem~\ref{thm:main}]
For every quotient \(X\) of \(G\) we have \(d_p(X)\le d_p(G)\) for all
primes \(p\), since the image of a Sylow \(p\)-subgroup under an
epimorphism is a Sylow \(p\)-subgroup. In particular, \(\delta(X)\le d\).

We construct a normal series of \(G\), starting with \(X=G\).
Let \(R\) be the solvable radical of \(X\). By Lemma~\ref{lem:height},
\(h(R)\le4d-2\) if \(R\ne1\). The inequality also holds for \(R=1\),
since \(d\ge1\). The terms of the upper
Fitting series of \(R\) are characteristic in \(R\), hence normal in
\(X\). Their inverse images in \(G\) contribute at most \(4d-2\)
nilpotent factors.

If \(X/R=1\), we stop. Otherwise, choose a minimal normal subgroup
\(M\) of \(X/R\). Since \(X/R\) has trivial solvable radical, \(M\)
is nonsolvable. The inverse images of \(1\) and \(M\) under the natural
map \(G\to X/R\) give one nonabelian chief factor of \(G\). We continue
with \((X/R)/M\) in place of \(X\).

At each such step, Lemma~\ref{lem:tate} gives
\[
  d_2(X)\ge d_2(X/R)>d_2\bigl((X/R)/M\bigr).
\]
Thus the number \(b\) of nonabelian chief factors in our series is
at most \(d_2(G)\le d\). We encounter at most \(b+1\) solvable radicals,
so the number \(\ell\) of nilpotent factors satisfies
\(\ell\le(4d-2)(b+1)\).

By the theorem of Guralnick~\cite{Gur} and Lucchini~\cite{Luc}, \(G\)
is \((d+1)\)-generated. Applying Lemma~\ref{lem:series} with \(r=d+1\)
to the series just constructed yields
\[
\begin{aligned}
 \dI(G)&\le \ell d+2b+1\\
       &\le (4d-2)(b+1)d+2b+1\\
       &\le (4d-2)(d+1)d+2d+1=4d^3+2d^2+1.
\end{aligned}
\]
If \(G\) is solvable, then \(b=0\) and \(\ell\le4d-2\), whence
\(\dI(G)\le(4d-2)d+1=4d^2-2d+1\).
\end{proof}

\newpage
\section{Orders and fixed spaces}\label{sec:orders}

Fix distinct primes \(p,q\) for the remainder of the paper. We prove
Theorem~\ref{thm:primes} by induction on \(k\). Given a finite solvable
group \(B\) with \(d(B)=2\), \(\pi(B)=\{p,q\}\) and \(\dI(B)=k\),
we shall construct epimorphisms
\[
  G\longrightarrow E\longrightarrow H\longrightarrow B
\]
with abelian kernels. All four groups will be generated by two elements
and have the same prime divisors. We shall show that \(\dI(G)>k\)
and then select a quotient of \(G\) with invariable generating number
exactly \(k+1\).

The key idea of the construction is to ensure that,
whenever \(g_1,\ldots,g_r\) invariably generate \(G\)
and \(h_1,\ldots,h_r\) are their respective images in \(H\),
we have
\[
\sum_{i=1}^r\frac{1}{|h_i|}\geq 1.
\]
We shall choose \(H\) in such a way that every element
of \(H\) of order at most \(k\) belongs to the kernel
of the epimorphism onto \(B\).
Thus, if \(G\) could be invariably generated by \(k\)
elements, the above inequality would imply that at least
one of them has trivial image in \(B\), contradicting
the assumption that \(\dI(B)=k\).

All three epimorphisms will be obtained by means of
the following construction.

Let \(F\) be the free group on \(x,y\). For \(R\) normal of finite index
in \(F\) and \(m\ge2\), put
\[
 E_m(R)=F/(R'R^m), \text { where } R'=[R,R] \text { and }R^m=\langle r^m\mid r\in R\rangle.
\]
By the Nielsen--Schreier theorem and the Schreier index formula, \(R\)
is free of rank \(1+[F:R]\). Hence the natural epimorphism onto \(F/R\)
gives an exact sequence
\[
  1\longrightarrow R/(R'R^m)\longrightarrow E_m(R)
    \longrightarrow F/R\longrightarrow1,
    \qquad R/(R'R^m)\cong C_m^{\,1+[F:R]}.
\]
Thus \(E_m(R)\) is finite and generated by the images of \(x,y\).
It is solvable if \(F/R\) is solvable, and
\(\pi(E_m(R))=\pi(F/R)\cup\pi(m)\), where \(\pi(m)\) is the set
of prime divisors of \(m\).

\begin{lemma}\label{orders}
Let \(B=F/R_0\) have order divisible only by \(p\) and \(q\), and let
\(H=E_{(pq)^k}(R_0)\), where \(k\ge2\). Every element of \(H\)
with nonidentity image in \(B\) has order greater than \(k\).
\end{lemma}

\begin{proof}
Suppose \(w\in F\) maps to \(b\in B\) of order \(t>1\), and let \(U\)
be the inverse image of \(\langle b\rangle\) in \(F\). Identify $\langle b\rangle$  with \(\mathbb Z/t\mathbb Z\) by sending \(b\) to \(1\). Since \(U\)
is free, the map \(U\to\mathbb Z/t\mathbb Z\) lifts to a homomorphism
\(\alpha:U\to\mathbb Z\). Thus \(\alpha(w)\equiv1\pmod t\) and
\(\alpha(R_0)\subseteq t\mathbb Z\).

Let \(s\) be the order of the image of \(w\) in \(H\). We have
\[
  w^s\in R_0'R_0^{(pq)^k}
  \quad\Longrightarrow\quad s\alpha(w)\in t(pq)^k\mathbb Z.
\]
Note that for any prime \(r\mid t\), we have \(r\in\{p,q\}\).
Moreover, $\alpha(w)$ is prime to $t,$ hence $r^k$ must divide $s.$  So \(s\ge 2^k>k\).
\end{proof}

Our next aim is to construct an irreducible
\(\mathbb F_q E\)-module \(V\) such that
\[
\frac{\dim C_V(e)}{\dim V}\leq\frac{1}{|h|}
\]
whenever \(h\) is the image of \(e\in E\) in \(H\).
The idea is to exploit the fact that, on a regular
\(H\)-orbit, every element \(h\in H\) acts as a
permutation all of whose cycles have length \(|h|\).

\begin{lemma}\label{orbit}
	Let \(H=F/R\) be a finite group of order \(n\geq 6\),
	let \(E=E_p(R)\) and put
	\[
	A=\ker(E\to H)=R/(R'R^p).
	\]
	Then \(H\) has a regular orbit on the dual space
	\(A^*=\Hom(A,\mathbb F_p)\).
\end{lemma}

\begin{proof}
	Since \(A\) is abelian, the conjugation action of \(E\)
	on \(A\) induces an action of \(H\) on \(A\), and hence
	on \(A^*\). Recall that
	\[
	\dim_{\mathbb F_p}A^*=1+n.
	\]
	
	We first show that, for every element \(h\in H\) of
	order \(t\), we have
	\[
	\dim_{\mathbb F_p}C_{A^*}(h)=1+\frac{n}{t}.
	\]
	Let \(U\) be the inverse image of \(\langle h\rangle\)
	under the natural epimorphism from \(F\) onto \(H\).
	Notice that
	\[
	[U:R]=t\qquad\text{and}\qquad [F:U]=n/t.
	\]
	
	We may identify \(A^*\) with the space of homomorphisms
	from \(R\) to the additive group of \(\mathbb F_p\),
	since every such homomorphism vanishes on \(R'R^p\).
	Under this identification, a homomorphism
	\(\lambda:R\to\mathbb F_p\) is fixed by \(h\) if and
	only if
	\[
	\lambda(u^{-1}ru)=\lambda(r)
	\qquad\text{for all }r\in R,\ u\in U.
	\]
	Equivalently, \([R,U]\leq\ker\lambda\). Hence
	\[
	C_{A^*}(h)\cong\Hom(R/[R,U],\mathbb F_p).
	\]
	
	We claim that \([R,U]=U'\).
	Indeed, \(R/[R,U]\) is central in \(U/[R,U]\) and
	the quotient of \(U/[R,U]\) by \(R/[R,U]\) is cyclic.
	It follows that \(U/[R,U]\) is abelian, so that
	\(U'\leq[R,U]\). The reverse inclusion is immediate.
	
	By the Schreier index formula, \(U\) is a free group
	of rank \(1+n/t\). Consequently, \(U/U'\) is a free
	abelian group of rank \(1+n/t\).
	Since \(R/U'\) has finite index in \(U/U'\), it is
	also free abelian of the same rank. Therefore
	\[
	\dim_{\mathbb F_p}C_{A^*}(h)
	=\dim_{\mathbb F_p}\Hom(R/U',\mathbb F_p)
	=1+\frac{n}{t},
	\]
	as claimed.
	
	We now show that some element of \(A^*\) has trivial
	stabilizer in \(H\). Since every nonidentity element
	of \(H\) has order at least two, we have
	\[
	|C_{A^*}(h)|\leq p^{1+n/2}
	\qquad\text{for every }1\ne h\in H.
	\]
	It follows that
	\[
	\left|\bigcup_{1\ne h\in H}C_{A^*}(h)\right|
	\leq (n-1)p^{1+n/2}
	<p^{1+n}=|A^*|,
	\]
	where the strict inequality follows from
	\(n-1<2^{n/2}\leq p^{n/2}\), since \(n\geq6\).
	Any element of \(A^*\) outside this union has trivial
	stabilizer in \(H\).
\end{proof}

\begin{lemma}\label{weights}
	With the notation of Lemma~\ref{orbit}, there exists a
	nonzero irreducible \(\mathbb F_q E\)-module \(V\) such that
	\(C_V(A)=0\) and
	\[
	\frac{\dim_{\mathbb F_q}C_V(e)}
	{\dim_{\mathbb F_q}V}
	\leq \frac{1}{|h|}
	\]
	for every \(e\in E\) with image \(h\in H\).
\end{lemma}

\begin{proof}
	Let \(K\) be an algebraic closure of \(\mathbb F_q\)
	and fix a primitive \(p\)-th root of unity \(\zeta\) in \(K\).
	Given an \(\mathbb F_q E\)-module \(V\), put
	\[
	\overline V=K\otimes_{\mathbb F_q}V.
	\]
	Since \(A\) is an elementary abelian \(p\)-group and
	\(p\ne q\), we have the weight space decomposition
	\[
	\overline V=\bigoplus_{\mu\in A^*}V_\mu,
	\]
	where
	\[
	V_\mu=\{v\in\overline V\mid
	av=\zeta^{\mu(a)}v\text{ for every }a\in A\}.
	\]
	We say that \(\mu\) is a weight of \(V\) if \(V_\mu\ne0\).
	
	We first show that it suffices to find an irreducible
	\(\mathbb F_q E\)-module \(V\) such that every weight
	of \(V\) has trivial stabilizer in \(H\).
	
	Indeed, suppose that \(V\) has this property.
	In particular, the zero element of \(A^*\) is not a
	weight of \(V\), so \(C_V(A)=0\).
	Let \(e\in E\) and let \(h\) be its image in \(H\).
	Since \(A\) is normal in \(E\), the element \(e\)
	permutes the weight spaces of \(\overline V\)
	according to the action of \(h\) on the weights.
	By our assumption, every cycle of this permutation
	has length \(t=|h|\).
	
	Consider one such cycle, say
	\[
	V_{\mu_1},V_{\mu_2},\ldots,V_{\mu_t},
	\]
	and put
	\[
	U=V_{\mu_1}\oplus\cdots\oplus V_{\mu_t}.
	\]
	Clearly all these weight spaces have the same dimension.
	Moreover, a vector of \(U\) fixed by \(e\) is uniquely
	determined by its component in \(V_{\mu_1}\).
	Consequently,
	\[
	\dim_K C_U(e)\leq\dim_K V_{\mu_1}
	=\frac{\dim_K U}{t}.
	\]
	Summing over all the cycles, we obtain
	\[
	\dim_K C_{\overline V}(e)
	\leq\frac{\dim_K\overline V}{|h|}.
	\]
	The desired inequality now follows, since extension
	of scalars preserves the dimension of fixed spaces.
	
	It remains to construct an irreducible module with
	the required property.
	
	By Lemma~\ref{orbit}, there exists \(\lambda\in A^*\)
	with trivial stabilizer in \(H\).
	Let \(L=\ker\lambda\). Since \(A/L\) is cyclic of
	order \(p\) and \(p\ne q\), there exists a nontrivial
	irreducible \(\mathbb F_q[A/L]\)-module \(W\).
	We regard \(W\) as an \(A\)-module in the natural way.
	
	Notice that every weight of \(W\) is a nonzero scalar
	multiple of \(\lambda\). Indeed, \(L\) acts trivially
	on \(W\), so every weight of \(W\) vanishes on \(L\).
	Moreover, \(C_W(A)=0\), since \(W\) is nontrivial
	and irreducible.
	It follows that every weight of \(W\) has trivial
	stabilizer in \(H\).
	
	Now let
	\[
	M=\Ind_A^E W.
	\]
	Since \(A\) is normal in \(E\), the restriction of \(M\)
	to \(A\) is a direct sum of conjugates of \(W\).
	Hence every weight of \(M\) is an \(H\)-conjugate of
	a weight of \(W\), and therefore has trivial stabilizer
	in \(H\).
	
	Taking any irreducible \(\mathbb F_q E\)-submodule
	\(V\) of \(M\), we obtain the required module.
\end{proof}

\section{An obstruction to invariable generation}\label{sec:affine}

We now give a complementary lower bound for invariable generating tuples.

\begin{lemma}\label{affine}
	Let \(E=F/N\) be finite, and let \(V\) be a nonzero irreducible
	\(\mathbb F_q E\)-module. Assume that \(E\) has a normal subgroup
	\(A\) of order coprime to \(q\) such that \(C_V(A)=0\).
	If \(g_1,\ldots,g_k\) invariably generate \(G=E_q(N)\) and
	\(e_1,\ldots,e_k\) are their respective images in \(E\), then
	\[
	\sum_{i=1}^k\dim_{\mathbb F_q} C_V(e_i)
	\geq \dim_{\mathbb F_q} V.
	\]
\end{lemma}

\begin{proof}
	Put \(m=\dim_{\mathbb F_q}V\) and denote by \(\bar x,\bar y\)
	the images in \(E\) of the free generators \(x,y\) of \(F\).
	For every pair \((u,v)\in V^2\), the assignments
	\[
	x\longmapsto(u,\bar x),\qquad
	y\longmapsto(v,\bar y)
	\]
	define a homomorphism from \(F\) to \(V\rtimes E\) mapping
	\(N\) into \(V\). Since \(V\) is elementary abelian of
	exponent \(q\), the kernel of this homomorphism contains
	\(N'N^q\). Thus we obtain a homomorphism
	\[
	\varphi_{u,v}:G\longrightarrow V\rtimes E.
	\]
	
	For every \(g\in G\), denote by \(\bar g\) its image in \(E\)
	and write
	\[
	\varphi_{u,v}(g)=(w_g(u,v),\bar g).
	\]
	Since
	\[
	w_{gh}=w_g+\bar g\,w_h
	\qquad\text{and}\qquad
	w_{g^{-1}}=-\bar g^{-1}w_g,
	\]
	the elements \(g\in G\) for which the map
	\(w_g:V^2\to V\) is \(\mathbb F_q\)-linear form a subgroup
	of \(G\). This subgroup contains the images of \(x\) and \(y\),
	since the corresponding maps are the two coordinate projections.
	Hence \(w_g\) is linear for every \(g\in G\).
	For simplicity, put \(w_i=w_{g_i}\).
	
	Suppose, by contradiction, that
	\[
	\sum_{i=1}^k\dim C_V(e_i)<m.
	\]
	Consider the linear map
	\[
	\psi:V^2\longrightarrow
	\bigoplus_{i=1}^k V/(1-e_i)V
	\]
	defined by
	\[
	\psi(u,v)=
	\bigl(w_i(u,v)+(1-e_i)V\bigr)_{i=1}^k.
	\]
	Since
	\[
	\dim V/(1-e_i)V=\dim C_V(e_i),
	\]
	we have
	\[
	\dim\ker\psi
	\geq 2m-\sum_{i=1}^k\dim C_V(e_i)>m.
	\]
		Let
	\[
	D=\{((1-\bar x)z,(1-\bar y)z)\mid z\in V\}.
	\]
	Clearly \(D\) is a subspace of \(V^2\) of dimension at most
	\(m\). Hence we may choose
	\[
	(u,v)\in\ker\psi\setminus D.
	\]
	
	We claim that \(\varphi_{u,v}\) is surjective.
	Suppose otherwise and put \(J=\varphi_{u,v}(G)\).
	Since \(J\) projects onto \(E\), the intersection \(J\cap V\)
	is an \(E\)-submodule of \(V\).
	As \(V\) is irreducible and \(J\ne V\rtimes E\), we have
	\(J\cap V=0\). Hence the natural projection of \(V\rtimes E\)
	onto \(E\) induces an isomorphism from \(J\) onto \(E\).
	
	Let \(A_0\) be the inverse image of \(A\) under this isomorphism.
	Consider the natural affine action of \(V\rtimes E\) on \(V\),
	given by
	\[
	(w,e)\cdot z=w+ez.
	\]
	Since \(q\) does not divide \(|A_0|\), averaging any
	\(A_0\)-orbit yields a fixed point of \(A_0\).
	Moreover, the difference of any two fixed points of \(A_0\)
	belongs to \(C_V(A)=0\).
	Thus \(A_0\) has a unique fixed point \(z\in V\).
	Since \(A_0\) is normal in \(J\), the point \(z\) is fixed
	by \(J\). In particular,
	\[
	u+\bar xz=z,\qquad v+\bar yz=z,
	\]
	whence
	\[
	(u,v)=((1-\bar x)z,(1-\bar y)z)\in D,
	\]
	a contradiction. This proves our claim.
	
	Finally, since \((u,v)\in\ker\psi\), for each \(i\) there
	exists \(z_i\in V\) such that
	\[
	w_i(u,v)=(1-e_i)z_i.
	\]
	It follows that
	\[
	(z_i,1)^{-1}\varphi_{u,v}(g_i)(z_i,1)=(0,e_i).
	\]
	Thus each of the elements
	\(\varphi_{u,v}(g_1),\ldots,\varphi_{u,v}(g_k)\)
	has a conjugate in the proper subgroup
	\(\{0\}\rtimes E\) of \(V\rtimes E\).
	This contradicts the fact that, since \(\varphi_{u,v}\)
	is surjective, these elements invariably generate
	\(V\rtimes E\).
\end{proof}
\begin{proof}[Proof of Theorem~\ref{thm:primes}]
For \(k=2\) take \(C_p^2\times C_q\). Suppose now that \(B=F/R_0\)
satisfies the theorem for \(k\). With the notation of
Section~\ref{sec:orders}, put
\[
 H=E_{(pq)^k}(R_0)=F/R,\qquad E=E_p(R)=F/N,\qquad G=E_q(N).
\]
Then \(G\) is solvable and \(\pi(G)=\{p,q\}\). Moreover, \(d(G)=2\),
since \(G\) is a quotient of \(F\) mapping onto \(B\).

Suppose that \(g_1,\ldots,g_k\) invariably generate \(G\). Write \(e_i\)
and \(h_i\) for the images of \(g_i\) in \(E\) and \(H\), respectively.
No \(g_i\) maps to \(1\) in \(B\), since otherwise the remaining \(k-1\)
images would invariably generate \(B\). Thus \(\ord{h_i}>k\) for every
\(i\) by Lemma~\ref{orders}. Since \(|H|\ge|B|\ge6\), we may take
\(V\) as in Lemma~\ref{weights}. The kernel \(A\) of \(E\to H\)
is a \(p\)-group and \(C_V(A)=0\), so Lemmas~\ref{affine}
and~\ref{weights} give
\[
 \dim V\le\sum_{i=1}^k\dim C_V(e_i)
       \le(\dim V)\sum_{i=1}^k\frac{1}{\ord{h_i}}<\dim V,
\]
a contradiction. Hence \(\dI(G)\ge k+1\).

To obtain a quotient with equality, let \(K=\ker(G\to B)\) and choose a series
\(K=K_0>K_1>\cdots>K_t=1\) of normal subgroups of \(G\) such that
each \(K_i/K_{i+1}\) is a chief factor of \(G\). These factors are
abelian, since \(G\) is solvable. By~\cite[Lemma~2.5(3)]{DLM},
\[
  \dI(G/K_i)\le\dI(G/K_{i+1})\le\dI(G/K_i)+1.
\]
Since \(\dI(G/K_0)=k\) and \(\dI(G/K_t)>k\), some quotient \(G/K_i\)
satisfies \(\dI(G/K_i)=k+1\). As it still maps onto \(B\), we have
\(d(G/K_i)=2\) and \(\pi(G/K_i)=\{p,q\}\), completing the induction.
\end{proof}

\medskip
\noindent\textbf{Declaration on the use of generative AI.}
The authors used OpenAI's ChatGPT to assist with literature searches,
the development and checking of proofs, computations in finite cases,
and the organization and editing of the manuscript. The authors take
full responsibility for the originality, accuracy and integrity of the
manuscript, including all results, proofs and references.

\end{document}